\documentclass[10pt]{amsart}
\usepackage{amsthm}
\usepackage{graphicx}
\usepackage{amssymb}
\usepackage{color}
\usepackage{tikz}
\usepackage{amsmath}
\usepackage{hyperref}
\usepackage{float}
\usepackage{enumerate}
\usepackage{tikz-cd}

\newtheorem{theorem}{Theorem}[section]

\newtheorem{lemma}[theorem]{Lemma}

\newtheorem{proposition}[theorem]{Proposition}
\newtheorem{corollary}[theorem]{Corollary}
\newtheorem{remark}[theorem]{Remark}

 \newcommand{\RR}{\mathbb{R}}
 
\newcommand{\ZZ}{{\mathbb Z}}

\newcommand{\cB}{\mathcal{B}}

\newcommand{\cE}{\mathcal{E}}

\newcommand{\cH}{\mathcal{H}}

\newcommand{\cJ}{\mathcal{J}}

\newcommand{\cR}{\mathcal{R}}

\newcommand{\Ric}{\operatorname{Ric}}

\newcommand{\osc}{\mathrm{osc}}
\newcommand{\ddc}{\mathrm{dd^c}}
\newcommand{\tr}{\mathrm{tr}}

\title{The optimal destabilizing ray of K-energy}

\begin{document}

\author{Kewei Zhang}

\begin{abstract}
Given any $p\geq 1$, we give a completely elementary construction for the optimal destabilizing geodesic ray of the K-energy on $(\mathcal E^p,d_p)$. Our construction does not rely on the theory of Calabi flow and works for any abstract lower semicontinuous functional defined on a complete geodesic metric space satisfying some natural conditions. It is further shown that the slope at infinity of the K-energy along our optimal ray is related to some $L^q$ version of Calabi's energy, where $q=\frac{p}{p-1}$. 
\end{abstract}

\maketitle

\setcounter{tocdepth}{1}

\tableofcontents

\section{Introduction}

Let $(X,\omega)$ be a compact K\"ahler manifold of dimension $n$ and volume $V=\int_X\omega^n$. Denote by $\cH=\cH_\omega$ the space of smooth K\"ahler potentials and $\cE^p$ the finite energy space equipped with Darvas' $d_p$-metric \cite{Dar15}, where $p\geq 1$ is fixed in the following discussions. We also denote by $\cR^p$ the space of finite energy geodesic rays in $\cE^p$ (emanating from $0$).

Let 
$$
K:\ \cE^p\to\RR\cup\{+\infty\}
$$
denote Mabuchi's $K$-energy, extended to $\cE^p$ in the sense of \cite{BDL17}.
Recall that $(\cE^p,d_p)$ is a complete geodesic metric space and $K(\cdot)$ is convex and lower semicontinuous (lsc) on $\cE^p$ with respect to $d_p$. For any geodesic ray $\{u_t\}\in\cR^p$, the radial $K$-energy is defined as
$$
K\{u_t\}:=\lim_{t\to\infty}\frac{K(u_t)}{t}.
$$

For any $u\in\cE^p$ define
\begin{equation}
    \label{eq:def-gradient}
    |\partial K|_p(u):=
    \begin{cases}
\sup_{u\neq v\in\cE^p}\frac{\left(K(u)-K(v)\right)_+}{d_p(u,v)},\ & K(u)<+\infty,\\
+\infty,\ &\text{otherwise.}
    \end{cases}
\end{equation}
Note that $|\partial K|_p\not\equiv +\infty$ on $\cE^p$. In fact, for any $u\in\cH\subset\cE^p$, one has
\begin{equation}
    \label{eq:grd=Ca}
    |\partial K|_p(u)=C_q(u):=\left(\frac{1}{V}\int_X|S(u)-\bar S|^q\omega^n_u\right)^{1/q}.
\end{equation}
Here $q:=\frac{p}{p-1}$ is the conjugate exponent of $p$. When $p=1$ we set $q=\infty$ and $$C_\infty(u):=||S(u)-\bar S||_{L^\infty},$$ 
where $S(u)$ denotes the scalar curvature of the metric $\omega_u:=\omega+\ddc u$ (with $\ddc=\frac{i}{2\pi}\partial\bar\partial$) and $\bar S$ is the average of the scalar curvature. The gradient identity \eqref{eq:grd=Ca} should be well known. Since we could not find a suitable reference, a quick proof is included in Proposition \ref{prop:smooth-slope} (when $p=2$ this was also proved in \cite{Str,Xia2021} by invoking the theory of Calabi flow).

Let us further introduce 
\begin{equation}
    \label{eq:def-sigma}
    \sigma_p:=\inf_{u\in\cE^p}|\partial K|_p(u).
\end{equation}

Here is the main result of this paper.

\begin{theorem}
\label{thm:main-ray}
    For any unit-speed geodesic ray $\{u_t\}\in\cR^p$ one has
    $$
    K\{u_t\}\geq-\sigma_p.
    $$
    Moreover, there exists a unit-speed geodesic ray $\{u_t\}\in\cR^p$ attaining the above equality. This ray is unique, if we further assume that $p>1$ and $\sigma_p>0$.
\end{theorem}

When $p=2$ this was first proved by Xia \cite[Theorem~1.1 and Corollary~1.2]{Xia2021}, using the `weak Calabi flow'; see also \cite[\S3.2]{Der18} for some related discussions for general $p$, surrounding a conjecture of Donaldson \cite{Don05}. Our argument here is completely different, which is elementary in that it avoids gradient flow and applies to any abstract lsc functional defined on a complete metric space together with some natural conditions. The key observation is that the classical Ekeland's variational principle implies that $\sigma_p$ is equal to the non-coercivity threshold of the K-energy (see Corollary \ref{cor:threshold}):
\begin{equation}
    \label{eq:sigma-p=inf-lambda}
    \sigma_p=\inf\left\{\lambda\geq 0: \inf_{u\in\cE^p}\left(K(u)+\lambda d_p(0,u)\right)>-\infty\right\}.
\end{equation}
Then the existence of the optimal destabilizing ray follows from some fundamental properties of K-energy and the metric structure of $(\cE^p,d_p)$.

Finally, we point out that $\sigma_p$ can be related to the $L^q$-Calabi energy. Indeed, when $p=2$, recent manuscripts \cite[Theorem~8.1]{His26} and \cite[Theorem~1.2]{LiWang26} established that
$$
\sigma_2=\inf_{u\in\cH}C_2(u),
$$
which solves a problem originating from \cite{Don05,Str,Xia2021}.
In fact the following more general identity holds.
\begin{theorem}
    For any $p\geq 1$ and $q:=\frac{p}{p-1}\in(1,+\infty]$, one has$$
\sigma_p=\inf_{u\in\cH}C_q(u).
$$
\end{theorem}

The proof uses similar mechanism as in \cite{His26,LiWang26}. But we do find a way to make the argument more transparent, by viewing the proof as a variant of Ekeland's principle (see Proposition \ref{prop:reg-Ekeland}). For details, we refer to \S\ref{sec:calabi}.

\hfill\\
\textbf{Acknowledgments.}
We are grateful to T. Darvas for generously sharing his views on the metric geometry of K-energy, which triggered this work.

\hfill\\
\textbf{Use of AI.}
We only used AI's assistance in \S\ref{sec:calabi}. We take responsibility for its correctness.

\section{Ekeland variational principle}
\label{sec:ekeland}

Let $(M,d)$ be a complete metric space and $F:M\to\RR\cup\{+\infty\}$ be a lsc function, which is not identically $+\infty$.

We can define $|\partial F|$ as in \eqref{eq:def-gradient}:
\begin{equation*}
    |\partial F|(u):=
    \begin{cases}
\sup_{u\neq v\in M}\frac{\left(F(u)-F(v)\right)_+}{d(u,v)},\ & F(u)<+\infty,\\
+\infty,\ &\text{otherwise.}
    \end{cases}
\end{equation*}
We will further assume that $|\partial F|\not\equiv+\infty$ on $M$. Note that when $F$ is convex, this quantity coincides with the classical metric gradient used in \cite{Xia2021}.

Let us now argue that \eqref{eq:sigma-p=inf-lambda} holds in this general setting as well.
For this we will need the following direct consequence of Ekeland's variational principle \cite[Theorem~1.1]{Ekeland74}.

\begin{proposition}
\label{prop:ekeland}
Assume that for some $o\in M$, $\sigma\geq 0$ and $D\geq 0$ one has
$$
F(z)\geq F(o)-\sigma d(o,z)-D\text{ for all }z\in M,
$$
then for each $\varepsilon>0$ there exists $y\in M$ satisfying
$$
d(y,o)\leq \frac{D}{\varepsilon}\text{ and }|\partial F|(y)\leq\sigma+\varepsilon.
$$
\end{proposition}

\begin{proof}
Consider $G(z):=F(z)+\sigma d(o,z)$. Then $G$ is lsc and bounded from below on $M$, with $G(o)=F(o)<+\infty$. Thus for any $\varepsilon>0$ Ekeland's principle produces $y\in M$ satisfying
$$
G(y)\leq G(o)-\varepsilon d(y,o)\text{ and }G(y)\leq G(z)+\varepsilon d(y,z)\text{ for all }z\in M.
$$
The first inequality implies that
$$
d(y,o)\leq \frac{1}{\varepsilon}(G(o)-G(y))=\frac{1}{\varepsilon}(F(o)-F(y)-\sigma d(y,o))\leq\frac{D}{\varepsilon}.
$$
The second gives
$$
F(y)\leq F(z)+\sigma(d(o,z)-d(o,y))+\varepsilon d(y,z)\leq F(z)+(\sigma+\varepsilon)d(y,z),
$$
so that $|\partial F|(y)\leq\sigma+\varepsilon$, finishing the proof.

\end{proof}

\begin{corollary}
\label{cor:threshold}
Given any base point $o\in M$ with $F(o)<+\infty$, one has
$$
\inf_{x\in M}|\partial F|(x)
=\inf\left\{\sigma\geq 0:\inf_{z\in M}\big(F(z)+\sigma d(o,z)\big)>-\infty\right\}.
$$
\end{corollary}

\begin{proof}
For any $x\in M$ with $|\partial F|(x)<+\infty$, we obtain from definition that
$$
F(z)\geq F(x)-|\partial F|(x)\cdot d(x,z),\ z\in M.
$$
By triangle inequality, this easily implies that $$\inf_{z\in M}\big(F(z)+|\partial F|(x)\cdot d(o,z)\big)>-\infty.$$

Conversely, assume that $\sigma\geq 0$ satisfies $\inf_{z\in M}\big(F(z)+\sigma\cdot d(o,z)\big)>-\infty.$ Such $\sigma$ indeed exists by the previous step, since we assumed $|\partial F|\not\equiv+\infty$. Thanks to Proposition \ref{prop:ekeland}, one can find $D\geq 0$, $\varepsilon_i\searrow 0$ and $y_i\in M$ such that
$$
|\partial F|(y_i)\leq\sigma+\varepsilon_i.
$$
From this we conclude.
\end{proof}

The above result readily implies that any unit-speed geodesic ray $\{u_t\}$ emanating from $o$ satisfies
\begin{equation}
    \label{eq:slope-lower-bound}
    \liminf_{t\to\infty}\frac{F(u_t)}{t}\geq -\inf_{x\in M}|\partial F|(x).
\end{equation}

Next, we move on to the construction of an optimal destabilizing geodesic ray that attains the above equality. For this we will put some additional minimal assumptions on $(M,d)$ and $F$, then the ray is constructed as in \cite[\S4.2]{Xia2021}.

\textbf{Assumptions.} For $(M,d)$, $F$ and $o\in M$ with $F(o)<+\infty$, we further assume:

\begin{enumerate}[(i)]
\item For any $z\in M$ with $z\neq o$ there exists a unique geodesic $[0,1]\ni t\mapsto [o,z]_{t}$ joining $o$ and $z$.
\item $F$ is convex along these geodesics.
\end{enumerate}
In addition, assume that on $(M,d)$ there is a notion of weak convergence such that

\begin{enumerate}[(a)]
    \item every sequence with $d(o,z_j)$ and $F(z_j)$ being bounded above has a convergent subsequence in $M$;
    \item both $z\mapsto F(z)$ and $z\mapsto d(o,z)$ are lsc with respect to this convergence;
    \item Given a sequence $z_i$ weakly convergent to $z$, $[o,z_i]_t$ weakly converges to $[o,z]_t$ for each $t\in[0,1]$.
\end{enumerate}

\begin{proposition}
\label{prop:abstract-ray}
Under the above assumptions, if $\inf_M|\partial F|>0$, there exists a unit-speed geodesic ray $\{u_t\}$ emanating from $o$ such that
$$
\lim_{t\to\infty}\frac{F(u_t)}{t}=-\inf_M|\partial F|.
$$
\end{proposition}

\begin{proof}
Write $\beta:=\inf_M|\partial F|>0$ and
pick a sequence $0<\lambda_j\nearrow \beta$. Using Corollary \ref{cor:threshold}, we can pick a sequence $z_j\in M$ satisfying
$$
F(z_j)\leq F(o)-\lambda_j d(o,z_j)-j.
$$
Let $d_j:=d(o,z_j)$. We first claim that $d_j\to\infty$. Indeed, by Corollary \ref{cor:threshold}, we can pick $\sigma>\beta$ and $D\geq 0$ such that
$$
F(z_j)\geq F(o)-\sigma d(o,z_j)-D\text{ for all }j\geq 1.
$$
Thus $d_j\geq\frac{j-D}{\sigma-\lambda_j}\to \infty$, as claimed.

Let $[0,d_j]\ni t\mapsto u^j_t$ be the unit-speed geodesic joining $o$ and $z_j$ (by assumption (i)). So for any $k\in \ZZ_+$ and $j\gg 1$, one has $d(o,u^j_k)=k$ and convexity (ii) gives
$$
F(u^j_k)-F(o)\leq \frac{k}{d_j}(F(z_j)-F(o))\leq -\lambda_j k-\frac{jk}{d_j}\leq -\lambda_j k.
$$
Using compactness (a), we can apply a diagonal argument to obtain a subsequence of $z_j$ (which we still index by $j$), such that for any $k\in\ZZ_+$, $u^j_k$ converges weakly to some $u_k\in M$.

By (b) it holds that
$
F(u_k)-F(o)\leq \liminf_{j\to\infty}F(u^j_k)-F(o)\leq -\beta k<0,
$
so that $u_k\neq o$. 
Then for any two integers $k>l\geq 1$, using (i) and (c) we deduce that
$
u^j_{l}=[o,u^j_k]_{l/k}\to [o,u_k]_{l/k}\text{ weakly},
$
which forces that
$$
[o,u_k]_{l/k}=u_l.
$$
So we can put (recall $u_k\neq o$) $$h:=\frac{d(o,u_k)}{k}>0,$$ which is independent of $k\geq 1$.
Furthermore, by uniqueness of geodesics (i), we deduce that $[o,u_l]_t=[o,u_k]_{lt/k}$ holds for all $t\in[0,1].$
So we have a well-defined and non-trivial geodesic ray $[0,+\infty)\ni t\mapsto u_t$ by assigning to each $t\geq 0$ the member
$$
u_t:=[o,u_k]_{t/k}\text{ for any }k\geq t.
$$

Now we apply (b) and convexity (ii) to deduce that
$$
\frac{F(u_k)-F(o)}{k}\leq\liminf_{j\to\infty}\frac{F(u^j_k)-F(o)}{k}\leq \limsup_{j\to\infty}\frac{F(z_j)-F(o)}{d_j}\leq -\lim_{j\to\infty}\lambda_j=-\beta.
$$
Finally, note that (by (b))
$$
h=\frac{d(o,u_k)}{k}\leq \liminf_{j\to\infty}\frac{d(o,u^j_k)}{k}=1.
$$
We then get
$$
\lim_{k\to\infty}\frac{F(u_k)}{d(o,u_k)}=\lim_{k\to\infty}\frac{F(u_k)}{kh}\leq-\frac{\beta}{h}\leq -\beta.
$$
In view of \eqref{eq:slope-lower-bound}, this forces that equality holds everywhere, so that $h=1$ and $\{u_t\}$ is the desired unit-speed destabilizing ray.
\end{proof}

\begin{remark}
The above result also holds if we replace all the additional assumptions on $(M,d)$ by the uniform convexity property as in \cite[Theorem 1.1]{DL19}. The proof is left as an exercise to the interested readers.
\end{remark}

\section{The gradient of K-energy at a smooth point}

In this part we record a quick proof for the following gradient formula, which we learned from T. Darvas.

\begin{proposition}
\label{prop:smooth-slope}
For any $p\geq 1$ and $u\in\cH$ one has $|\partial K|_p(u)=C_q(u)$.
\end{proposition}

\begin{proof}
For any $u\neq v\in\cH$, let $[0,1]\ni t\mapsto v_t\in\cE^p$ be the geodesic joining $u$ and $v$.
     Then convexity of K-energy and the derivative formula in \cite{BerBern17} give
    \begin{equation*}
        \begin{split}
             K(v)&\geq K(u)+\frac{d}{ds}\bigg|_{s=0^+}K(v_s)\geq K(u)+\frac{1}{V}\int_X \dot v_0(\bar S-S(u))\omega^n_u\\
             &\geq K(u)-\left(\frac{1}{V}\int_X|\dot v_0|^p\omega^n_u\right)^{1/p}\left(\frac{1}{V}\int_X|\bar S-S(u)|^q\omega^n_u\right)^{1/q}.
        \end{split}
    \end{equation*}
  Using that $d_p(u,v)=\left(\frac{1}{V}\int_X|\dot v_0|^p\omega^n_u\right)^{1/p}$ \cite{Dar15} we obtain
  $$
  \frac{K(u)-K(v)}{d_p(u,v)}\leq C_q(u)\text{ for any }u\neq v\in\mathcal H.
  $$
  Then the same holds for any $u\in\cH$ and $v\in\cE^p$ with $u\neq v$ by the regularization result \cite[Theorem 3.2]{BDL17}. So we obtain
  $
  |\partial K|_p(u)\leq C_q(u),\ u\in\mathcal H.
  $

  For the reverse direction, let us consider any $f\in C^\infty(X,\mathbb R)$ and put $v_s:=u+sf\in\cH$ for $|s|\ll 1.$
  Then
  $$
  d_p(u,v_s)\leq\int_0^s\left(\frac{1}{V}\int_X|f|^p\omega_{v_t}^n\right)^{1/p}dt=s\cdot ||f||_{L^p(\omega^n_u)}+o(s),
  $$
  $$
  K(v_s)=K(u)+\frac{s}{V}\int_X f(\bar S-S(u))\omega^n_u+o(s).
  $$
  So we obtain that
  $$
  |\partial K|_p(u)\geq\liminf_{s\to 0^+}\frac{(K(u)-K(v_s))_+}{d_p(u,v_s)}\geq \frac{\int_Xf(S(u)-\bar S)\omega^n_u}{||f||_{L^p(\omega^n_u)}V}.
  $$
  Taking supremum over $f\in C^\infty(X,\mathbb R)$ on the right hand side we obtain the norm of the map $f\mapsto \frac{1}{V}\int_Xf(S(u)-\bar S)\omega^n_u$ on $L^p$, which is simply $C_q(u)$. Namely,
  $$
  |\partial K|_p(u)\geq \left(\frac{1}{V}\int_X|\bar S-S(u)|^q\omega^n_u\right)^{1/q}=C_q(u),
  $$
  finishing the proof.
\end{proof}

\section{Proving the main result}

Let $(X,\omega)$ be a compact K\"ahler manifold of dimension $n$, as in the introduction. Recall that $K$-energy is defined as
$$
K(u)=Ent(u)-\cJ_{\Ric(\omega)}(u),\ u\in\cH,
$$
where $Ent(u)=\frac{1}{V}\int_X\log\frac{\omega^n_u}{\omega^n}\omega^n_u$ denotes the entropy, and, given any closed $(1,1)$-form $\chi$,
\begin{equation}
    \label{eq:def-twist-energy}
    \cJ_\chi:=\frac{1}{V}\int_X u \chi\wedge\sum_{i=0}^{n-1}\omega^i\wedge\omega^{n-1-i}_u- \frac{\bar \chi}{(n+1)V}\int_X u\sum_{i=0}^n\omega^i\wedge\omega^{n-i}_u
\end{equation}
denotes the twisted energy, with $\bar\chi:=\frac{n}{V}\int_X\chi\wedge\omega^{n-1}$. As shown in \cite{BDL17}, this functional admits a maximal lsc extension to $\cE^p$. Note also that $K(0)=0.$

We apply Proposition \ref{prop:abstract-ray} with $M=\cE^p$, $o=0$, $d=d_p$, $F=K$ and the weak topology induced by $d_1$. H\"older's inequality gives $d_1\leq d_p$. And we use throughout weak geodesics solving homogeneous Monge--Amp\`ere equations, which are unique by \cite[\S2.2, Theorems~2.2 and~2.3]{BDL17}. The following basic estimate is needed to verify the assumptions used in Proposition \ref{prop:abstract-ray} (cf. \cite[Lemma 4.3]{Xia2021}).

\begin{lemma}
\label{lem:radius}
If $u_j\in\cE^p$, $u\in\cE^1$, $d_1(u_j,u)\to0$ and $\sup_j d_p(0,u_j)<+\infty$, then $u\in\cE^p$ and
$
d_p(0,u)\leq\liminf_{j\to\infty}d_p(0,u_j).
$
\end{lemma}

\begin{proof}
Pick a subsequence (still denoted by $\{u_j\}$) such that the above liminf becomes a limit. Convergence in $d_1$ implies convergence in $L^1(\omega^n)$ \cite[Proposition~5.9]{Dar15}. So \cite[Proposition~2.7]{BDL17} ensures that $u\in\cE^p$.

Let $[0,1]\ni t\mapsto u^j_t$ be the finite energy weak geodesic segment joining $0$ and $u_j$ and put $\dot u^j_0$ to be its initial velocity. Similarly, let $[0,1]\ni t\mapsto u_t$ be the geodesic joining $0$ and $u$, and consider $\dot u_0$. Then \cite[Theorem~3.1]{DL19} gives
$
||\dot u_0^j-\dot u_0||_{L^1(\omega^n)}\leq d_1(u_j,u)\to 0,
$
so that, after passing to a further subsequence, $\dot u_0^j\to \dot u_0$ almost everywhere. Then we conclude using \cite[Lemma 3.13]{DNL} and Fatou's lemma.
\end{proof}

\begin{proof}[Proof of Theorem \ref{thm:main-ray}]
Proposition \ref{prop:smooth-slope} implies that $|\partial K|_p\not\equiv+\infty$. And \eqref{eq:slope-lower-bound} gives the slope lower bound for every unit-speed geodesic ray. The functional $K$ is $d_1$-lsc on $\cE^1$ \cite[Theorem 1.2]{BDL17}. If $d_p(0,u_j)$ and $K(u_j)$ are bounded above, energy--entropy compactness \cite[Corollary~4.8]{BDL17} gives a $d_1$-convergent subsequence. Its limit belongs to $\cE^p$ by Lemma \ref{lem:radius}. Finally, the finite energy segments are continuous in their endpoints in $d_1$ \cite[Proposition~4.3]{BDL17}. For endpoints in $\cE^p$ these same segments are constant-speed $d_p$-geodesics \cite[Theorem~4.17]{Dar15}. So we verify conditions (a), (b), (c). If $\sigma_p>0$, Proposition \ref{prop:abstract-ray} now gives a unit-speed ray of radial energy $-\sigma_p$. If $\sigma_p=0$, take $u_t=t$. Then $d_p(u_s,u_t)=|t-s|$ and $K(u_t)=K(0)$, so this ray attains equality.

It remains to prove the uniqueness of destabilizing ray when $p>1$ and $\sigma_p>0$, which follows the same argument as in \cite{Xia2021}. Let $\{u_t\}$ and $\{v_t\}$ be two unit-speed rays in $\cR^p$ with
$$
K\{u_t\}=K\{v_t\}=-\sigma_p.
$$
Let $w_t$ be the midpoint of the geodesic segment between $u_t$ and $v_t$. Convexity of K-energy gives
$$
K(w_t)\leq\frac{K(u_t)+K(v_t)}{2}\leq -\sigma_p t.
$$
By \eqref{eq:sigma-p=inf-lambda}, for each $\lambda>\sigma_p$ we have $D_\lambda\geq 0$ such that 
$
K(w_t)\geq -\lambda d_p(0,w_t)-D_\lambda.
$
This gives
$\lambda d_p(0,w_t)+D_\lambda\geq\sigma_p t$, so that
$
\liminf_{t\to\infty}\frac{d_p(0,w_t)}{t}\geq \frac{\sigma_p}{\lambda}.
$
Sending $\lambda\searrow\sigma_p$ we get that 
$$
\liminf_{t\to\infty}\frac{d_p(0,w_t)}{t}\geq 1.
$$

On the other hand,
put $r:=\max\{2,p\}$ and $c:=\min\{(p-1)/4,1/2^p\}$. The uniform convexity of $(\cE^p,d_p)$ (see \cite[Theorem~3.3]{DL19}) gives
\begin{equation*}
    d_p(0,w_t)^r+cd_p(u_t,v_t)^r\leq t^r.
\end{equation*}
So we deduce that
$
\lim_{t\to\infty}\frac{d_p(u_t,v_t)}{t}=0.
$
Buseman convexity (see \cite[Theorem 1.5]{CC18}) ensures that $u_t=v_t$ for all $t\geq 0.$
\end{proof}

\section{The Calabi energy identity (AI-assisted)}
\label{sec:calabi}

The goal of this part is to prove the following.

\begin{theorem}
\label{thm:main-energy}
    For any $p\geq 1$, one has
    $$
 \inf_{u\in\cE^p}|\partial K|_p(u)=\inf_{u\in\cH}C_q(u).
    $$
\end{theorem}

When $p=2$, this identity was recently proved in \cite{His26,LiWang26}. 
Here we present a modified proof that works for any $p\geq 1$, by using again the viewpoint of Ekeland's variational principle. 

\subsection{The proof strategy.}
Given any $\sigma>\sigma_p=\inf|\partial K|_p$, the identity \eqref{eq:sigma-p=inf-lambda} yields a constant $D\geq 0$ such that
$$
K(u)\geq -\sigma d_p(0,u)-D\text{ for any }u\in\cE^p.
$$

Then for any $\varepsilon>0$, applying Proposition \ref{prop:ekeland} we obtain $y\in\cE^p$ satisfying
$$
d_p(0,y)\leq \frac{D}{\varepsilon}\text{ and }|\partial K|_p(y)\leq \sigma+\varepsilon.
$$
In this way we do get a potential $y$ such that $|\partial K|_p(y)$ can be made arbitrarily close to $\sigma_p$. But this does not really help since such $y\in\cE^p$ is not necessarily smooth. The key point is to prove the following `regularized' Ekeland's variational principle.

\begin{proposition}
\label{prop:reg-Ekeland}
    Assume that for some $\sigma\geq 0$ and $D\geq 0$ one has
    $$
    K(u)\geq -\sigma d_p(0,u)-D\text{ for any }u\in\cE^p.
    $$
    Then for any $\varepsilon>0$ we can find a smooth potential $y\in\cH$ such that
    $$
d_p(0,y)\leq \frac{D}{\varepsilon}+\varepsilon\text{ and }|\partial K|_p(y)\leq \sigma+3\varepsilon.
$$
\end{proposition}

Theorem \ref{thm:main-energy} follows immediately from this.  Indeed, in view of \eqref{eq:sigma-p=inf-lambda}, we can send $\sigma_i\searrow \sigma_p$ and $\varepsilon_i\searrow 0$. Then Proposition \ref{prop:reg-Ekeland} produces a sequence $y_i\in\cH$ with $C_q(y_i)\to \sigma_p$ (recall Proposition \ref{prop:smooth-slope}), which immediately lets us conclude.

Proposition \ref{prop:reg-Ekeland} also implies a stronger form of \cite[Theorem 1.2]{BDL17}.  
    
    \begin{theorem}
         For any $p\ge 1$ and $u\in\cE^p$  one can find $\cH\ni u_i\xrightarrow{d_p}u$ such that $K(u_i)\to K(u)$ and $C_q(u_i)\to |\partial K|_p(u)$.
    \end{theorem}

\begin{proof}
If $|\partial K|_p(u)=+\infty$ then the assertion holds since $K$ and $|\partial K|_p$ are lsc. So put $\sigma:=|\partial K|_p(u)<+\infty$ and choose $v_i\in\cH$ with $d_p(v_i,u)\to0$ and $K(v_i)\to K(u)$ by \cite[Theorem 1.2]{BDL17}. Set $D_i:=K(v_i)-K(u)+\sigma d_p(u,v_i)\geq0$, so that $D_i\to0$. By \eqref{eq:def-gradient} and the triangle inequality,
$$
K(z)\geq K(v_i)-\sigma d_p(v_i,z)-D_i\text{ for all }z\in\cE^p.
$$
Applying Proposition \ref{prop:reg-Ekeland} to the reference metric $\omega_{v_i}$ and $\varepsilon_i=\sqrt{D_i}+i^{-1}$, we find $u_i\in\cH$ such that
$$
d_p(v_i,u_i)\leq D_i/\varepsilon_i+\varepsilon_i\to0\text{ and }C_q(u_i)\leq\sigma+3\varepsilon_i.
$$
Thus $d_p(u_i,u)\to0$. Using \eqref{eq:def-gradient} and Proposition \ref{prop:smooth-slope}, we also have
$$
-\sigma d_p(u,u_i)\leq K(u_i)-K(u)\leq C_q(u_i)d_p(u,u_i),
$$
which gives $K(u_i)\to K(u)$. Finally, as $|\partial K|_p$ is lsc, we deduce that
$$
\sigma\leq\liminf_i C_q(u_i)\leq\limsup_i C_q(u_i)\leq\sigma,
$$
finishing the proof.
\end{proof}

To prove Proposition \ref{prop:reg-Ekeland}, one needs to use some deep estimates for the cscK equation that originate from \cite{CC18}, whose strategy is summarized as follows.

For any $u\in\cH$ write $v_u$ for the initial velocity of the geodesic segment from $u$ to $0$ on $[0,1]$. Let $B_u$ be the dual function of $v_u$ in H\"older's inequality, i.e.,
$$
\frac{1}{V}\int_X v_u\cdot B_u\omega^n_u=\left(\frac{1}{V}\int_X|v_u|^p\omega^n_u\right)^{1/p}\left(\frac{1}{V}\int_X|B_u|^q\omega^n_u\right)^{1/q} = d_p(0,u)||B_u||_{L^q(\omega^n_u)}.
$$
We can slightly perturb $B_u$ into a smooth function, say $b_u$, which still satisfies the above identity up to some small error. Shifting $u$ by a constant we can further assume that $\int_X b_u\omega^n_u=0.$ Also pick $\lambda>0$ and assume by scaling $b_u$ that $$||b_u||_{L^q(\omega^n_u)}\leq \lambda.$$
Then the goal is to find a suitable $u\in\cH$ solving the equation
$$
\bar S-S(u)=b_u,
$$
which would give us $C_p(u)\leq \lambda$.
However, in general one cannot solve this equation without assuming suitable coercivity condition on the $K$-energy. But one can show that the solution does exist once $\lambda$ is chosen to dominate the non-coercive coefficient of K-energy, i.e., $\lambda>\sigma$. In fact, this extra condition together with the above almost H\"older equality will be enough to derive a priori bounds for the equation that leads to a genuine solution $u$. Since $\lambda$ can be made arbitrarily close to $\sigma$, we conclude.

In what follows, we spell out all the details. The contents below are suggested by AI, and we have verified the correctness.

\subsection{A function dual to the geodesic velocity}
Fix throughout
$$
\varepsilon>0,\ \lambda:=\sigma+2\varepsilon\text{ and }\delta:=\frac{\varepsilon^2}{\lambda}.
$$
For any $u\in\cH$, thanks to \cite{CTW17}, $v_u$ is continuous on $X.$ To make sure that the dual function of $v_u$ has mean zero, we need to normalize $u$ in a suitable way.

Adding $a(1-t)$ produces the geodesic segment from $u+a$ to $0$. Hence
$$
d_p(0,u+a)=||v_u-a||_{L^p(\omega^n_u)}\text{ and }
R(u):=\min_{a\in\RR}d_p(0,u+a)=\min_{a\in\RR}||v_u-a||_{L^p(\omega^n_u)}.
$$
The minima are attained because these functions of $a$ are continuous and coercive. Since $K(u+a)=K(u)$, the lower bound assumption in Proposition \ref{prop:reg-Ekeland} implies
\begin{equation}
    \label{eq:quotient-growth}
    K(u)\geq-\sigma R(u)-D.
\end{equation}
Using $R(u)$ makes it possible to choose the dual function of $u$ with mean zero, which is necessary to solve in the twisted scalar curvature equation \eqref{eq:twisted-path} below.

\begin{lemma}
\label{lem:dual}
For each $u\in\cH$ there is a continuous real function $B_u$ of mean zero with respect to $\omega^n_u$ satisfying
$$
||B_u||_{L^q(\omega^n_u)}\leq\lambda
\text{ and }\frac{1}{V}\int_X B_uv_u\,\omega^n_u\geq\lambda R(u)-\varepsilon^2.
$$
Any smooth real function $b$ with $\frac{1}{V}\int_X b\,\omega^n_u=0$ and $||b-B_u||_{L^\infty}\leq\varepsilon$ satisfies
\begin{equation}
    \label{eq:dual-est}
    ||b||_{L^q(\omega^n_u)}\leq\sigma+3\varepsilon
    \text{ and }\frac{1}{V}\int_X bv_u\,\omega^n_u\geq(\sigma+\varepsilon)R(u)-\varepsilon^2.
\end{equation}
\end{lemma}

\begin{proof}
For $p>1$ define
$$
N(w)=(\delta^p+||w||_{L^p(\omega^n_u)}^p)^{1/p}\text{ and }
G(w)=N(w)^{1-p}|w|^{p-2}w,
$$
with $|w|^{p-2}w=0$ at a zero of $w$. For $p=1$ use instead
$$
N(w)=\frac{1}{V}\int_X\sqrt{\delta^2+w^2}\,\omega^n_u\text{ and }
G(w)=\frac{w}{\sqrt{\delta^2+w^2}}.
$$
In either case the first variation of $N$ in the direction $h$ is $\frac{1}{V}\int_X G(w)h\,\omega^n_u$. Directly from these formulas,
$$
||w||_{L^p(\omega^n_u)}\leq N(w)\leq||w||_{L^p(\omega^n_u)}+\delta\text{ and }||G(w)||_{L^q(\omega^n_u)}\leq1.
$$
Moreover $0\leq N(w)-\frac{1}{V}\int_X wG(w)\omega^n_u\leq\delta$. For $p>1$ the difference is $\delta^p N(w)^{1-p}$, and for $p=1$ it is the integral of $\delta^2/\sqrt{\delta^2+w^2}$.

Let $a(u)$ minimize $N(v_u-a)$ over $a\in\RR$. For $p>1$ this is equivalent to minimizing the strictly convex integral of $|v_u-a|^p$. For $p=1$ the integrand $\sqrt{\delta^2+(v_u-a)^2}$ is strictly convex in $a$. Thus $a(u)$ exists and is unique in both cases. Set $$B_u:=\lambda G(v_u-a(u)).$$ The first variation in the constant direction shows that $B_u$ has mean zero. Pairing with $v_u-a(u)$ and using the bounds on $N$ gives
$$
\frac{1}{V}\int_X B_uv_u\,\omega^n_u\geq\lambda\big(N(v_u-a(u))-\delta\big)
\geq\lambda R(u)-\varepsilon^2.
$$
The continuity of $v_u$ follows from \cite{CTW17}, so $B_u$ is continuous, including at zeros of $v_u-a(u)$. For the last assertion take $a_0$ attaining $R(u)$. Since $b-B_u$ has mean zero,
$$
\left|\frac{1}{V}\int_X (b-B_u)v_u\,\omega^n_u\right|
\leq\varepsilon||v_u-a_0||_{L^1(\omega^n_u)}\leq\varepsilon R(u).
$$
Together with $||b||_{L^q(\omega^n_u)}\leq\lambda+\varepsilon$, this proves \eqref{eq:dual-est}.
\end{proof}

\subsection{Estimates along the continuity path}
Choose $C>0$ so that $$\chi:=\Ric(\omega)+C\omega$$ is positive. Recall the functionals $\cJ_\chi$ defined in \eqref{eq:def-twist-energy}. For $0\leq s\leq1$ set
$$
A_s=K+(1-s)\cJ_\chi=(1-s)A_0+sK.
$$
The potential $0$ minimizes $A_0$ since $A_0$ is convex \cite{BDL17} and $\tr_\omega\chi-\bar\chi=S(0)-\bar S$. So $$A_0(u)\geq A_0(0)=0$$ for all smooth $u$. For the moment suppose that $u\in\cH$ and $b\in C^\infty(X,\RR)$ solve
\begin{equation}
    \label{eq:twisted-path}
    \bar S-S(u)+(1-s)(\tr_{\omega_u}\chi-\bar\chi)=s b
    \text{ and }\int_X u\,\omega^n=0.
\end{equation}
The final goal is to solve the equation for some suitable $b$ at $s=1$. To this end, we derive some a priori bounds that are independent of derivatives of $b$.

\begin{lemma}
\label{lem:path-bounds}
Assume $\int_X b\,\omega^n_u=0$ and $||b-B_u||_{L^\infty}\leq\varepsilon$.
Then every solution $u$ to \eqref{eq:twisted-path} with $0<s\leq1$ satisfies
$$
R(u)\leq\frac{D}{\varepsilon}+\varepsilon\text{ and }A_s(u)\leq s\varepsilon^2.
$$
\end{lemma}

\begin{proof}
The left-hand side of \eqref{eq:twisted-path} appears in the first variation of $A_s$ at $u$. Integrating along the geodesic segment from $u$ to $0$ and using $A_0(u)\geq A_0(0)$, we get
$$
\frac{s}{V}\int_X bv_u\,\omega^n_u\leq A_s(0)-A_s(u)\leq s(K(0)-K(u)).
$$
After division by $s$, \eqref{eq:dual-est} and \eqref{eq:quotient-growth} give
$$
(\sigma+\varepsilon)R(u)-\varepsilon^2\leq K(0)-K(u)\leq\sigma R(u)+D.
$$
So we obtain $R(u)\leq \frac{D}{\varepsilon}+\varepsilon$. For the second assertion, use $\frac{1}{V}\int_X bv_u\,\omega^n_u\geq-\varepsilon^2$ (by \eqref{eq:dual-est}) in the first display and $A_s(0)=0$.
\end{proof}

\begin{lemma}
\label{lem:apriori}
Assume $\int_X b\,\omega^n_u=0$ and $||b-B_u||_{L^\infty}\leq\varepsilon$.
For every $1<r<\infty$ there are constants $k_0>0$ and $C_r$ depending only on $(X,\omega),p,\sigma,D,\varepsilon$ and, for $C_r$, on $r$, such that any the solution $u$ to\eqref{eq:twisted-path} satisfies
$$
k_0\omega\leq\omega_u\leq k_0^{-1}\omega\text{ and }
||u||_{W^{4,r}}+\left|\left|\log\frac{\omega^n_u}{\omega^n}\right|\right|_{W^{2,r}}\leq C_r.
$$
The Sobolev norms here are taken using the background metric $\omega$.
\end{lemma}

\begin{proof}
We first bound the entropy. If $a_0$ attains $R(u)$, the normalization of $u$ and Darvas' endpoint estimate \cite[Theorem~3]{Dar15} give
$$
|a_0|\leq\frac{1}{V}\int_X|u+a_0|\omega^n\leq C_n d_1(0,u+a_0)\leq C_n R(u).
$$
Consequently $d_p(0,u)\leq R(u)+|a_0|$ is bounded. The first variation of the Monge--Amp\`ere energy gives
$$
\left|\frac{1}{(n+1)V}\int_X u\sum_{j=0}^n\omega_u^j\wedge\omega^{n-j}\right|\leq d_1(0,u).
$$
 Also $m=\sup_X u$ satisfies $0\leq m\leq C_\omega$ by the Green function inequality for $\Delta_\omega u\geq-n$ and the normalization of $u$. The estimate
$$
\frac{1}{V}\sum_{j=0}^n\int_X(m-u)\omega_u^j\wedge\omega^{n-j}
\leq(n+1)(m+d_1(0,u))
$$
bounds all the summands, which are nonnegative. Using $|u|\leq m+(m-u)$ in \eqref{eq:def-twist-energy}, we get a uniform bound for $|\cJ_\eta(u)|$ whenever $\eta$ lies between fixed multiples of $\omega$. Put
$$
\eta_s=\Ric(\omega)-(1-s)\chi\text{ and }c_s=\bar\eta_s=\bar S-(1-s)\bar\chi.
$$
The energy formula gives $Ent(u)=A_s(u)+\cJ_{\eta_s}(u)$, so Lemma \ref{lem:path-bounds} bounds $Ent(u)$ from above.

Next write $F=\log\frac{\omega^n_u}{\omega^n}$ and $f_s=c_s-sb$. Equation \eqref{eq:twisted-path} becomes
\begin{equation}
    \label{eq:coupled-system}
    \omega_u^n=e^F\omega^n\text{ and }\Delta_u F=\tr_{\omega_u}\eta_s-f_s .
\end{equation}
We first obtain an upper bound for $f_s$. The choice of $a(u)$ in Lemma \ref{lem:dual} gives
$$
||v_u-a(u)||_{L^p(\omega^n_u)}\leq N(v_u-a_0)\leq R(u)+\delta.
$$
Since $||v_u||_{L^p(\omega^n_u)}=d_p(0,u)$ is bounded, so is $|a(u)|$. The subgeodesic $u-t\sup_Xu$ has final value at most zero, and the pointwise convexity in $t$ bounds the segment from above by its chord $(1-t)u$. Comparing the right derivatives at the common initial endpoint gives
\begin{equation}
    \label{eq:velocity-barriers}
    -\sup_X u\leq v_u\leq-u .
\end{equation}
Thus the negative part of $v_u-a(u)$ is bounded. For $p>1$ we have $N\geq\delta$ in the formula for $G$, and for $p=1$ we have $|G|\leq1$. In either case $B_u$ is bounded below. The assumed error bound gives a lower bound for $b$ and hence an upper bound $f_s\leq A$, where we choose $A>0$ independent of $s$.

We spell out the one-sided estimate needed at this point. In \eqref{eq:coupled-system} define
$$
\widetilde\eta_s=\eta_s+\frac{A-f_s}{n}\omega_u.
$$
Then $\widetilde\eta_s\geq-C_\omega'\omega$ and $\Delta_uF=\tr_{\omega_u}\widetilde\eta_s-A$. Apply Guo--Phong's estimate for the determinant to the power $1/n$ \cite[Theorem~3]{GP24}. In their convention take the background form $2\pi\omega$, so that $2\pi\omega+i\partial\bar\partial u=2\pi\omega_u$. The linearized operator is then $\Delta_u/n$, and the logarithmic density is $F/n$ up to a fixed normalization constant. The form $\theta=2\pi\widetilde\eta_s/n$ and the constant $c_\theta=A/n^2$ give exactly their second equation. The theorem allows a smooth real $(1,1)$-form and its upper estimates use only the lower bound on that form. Its entropy hypothesis of order one follows from
$$
\frac{1}{V}\int_X|F|\omega^n_u=Ent(u)+\frac{2}{V}\int_{\{F<0\}}(-F)e^F \omega^n\leq Ent(u)+2/e.
$$
Applied with the potential $u-\sup_Xu$, the theorem bounds $\osc_X u$ and $\sup_X F$. The mean-zero normalization now bounds $||u||_{L^\infty}$. Returning to the upper bound in \eqref{eq:velocity-barriers} gives an upper bound for $v_u$ as well. Both $B_u$ and $b$ are consequently bounded on both sides, and $||f_s||_{L^\infty}$ is uniformly bounded.

For $n\geq2$, apply the bounded-source estimates of Chen--Cheng to \eqref{eq:coupled-system} with the original form $\eta_s$ \cite[Theorem~3.1 and Corollary~3.1 in the arXiv version]{CC18}. The background metric is fixed, and the entropy, $||\eta_s||_{L^\infty}$ and $||f_s||_{L^\infty}$ are bounded. These are exactly the bounds entering the metric equivalence and the $W^{4,r}$ and $W^{2,r}$ estimates there. Their normalization $\sup_X u=0$ changes $u$ by a bounded constant.

When $n=1$, write $\eta_s=h_s\omega$. The equations reduce to
$$
\Delta_\omega F=h_s-f_s e^F\text{ and }\Delta_\omega u=e^F-1.
$$
The first right-hand side is bounded. Elliptic estimates bound $F$ in $W^{2,r}$ modulo its mean. Taking $r>1$ in real dimension two bounds $\osc_X F$, and $\frac{1}{V}\int_X e^F \omega^n=1$ then bounds the mean and $e^F$ from above and below. Taking $r>2$ also bounds the gradient of $F$, so $e^F$ is bounded in $W^{2,r}$ for every finite $r>1$. The second equation and the chosen normalization give the claimed $W^{4,r}$ bound for $u$.
\end{proof}

\subsection{Smoothing and the Leray--Schauder degree}
Fix $0<\alpha<1$. We work in the real Banach space
$$
\cB=\left\{u\in C^{2,\alpha}(X,\RR):\frac{1}{V}\int_X u\,\omega^n=0\right\}.
$$
Choose $r$ large enough that $W^{4,r}$ embeds continuously in $C^{2,\alpha}$. By Lemma \ref{lem:apriori} we may choose $R_*>0$ and $0<k<1$ so that the bounded open set
$$
\Omega=\{u\in\cB:||u||_{C^{2,\alpha}}<R_*\text{ and }\omega_u>k\omega\}
$$
contains $0$ and every smooth solution covered by that lemma, with strict inequalities. These constants have been chosen using only the size of the allowed error $\varepsilon$ in approximating $B_u$.

\begin{lemma}
\label{lem:smoothing}
The map $u\mapsto B_u$ extends continuously in $C^2$ to the closure of $\Omega$ in that topology, with values in $C^0(X)$. There are smooth functions $b_u$, for $u\in\overline\Omega$, depending continuously on $u$ in every spatial $C^m$ norm, such that
$$
\frac{1}{V}\int_X b_u\,\omega^n_u=0\text{ and }||b_u-B_u||_{L^\infty}\leq\varepsilon.
$$
\end{lemma}

\begin{proof}
We first show that $v_u$ varies continuously in $C^0$ when the initial endpoint varies in $C^2$. We give the estimate on any $C^2$-bounded family of smooth endpoints with a common positive lower metric bound. Realize the geodesic $U_u$ on the product of $X$ with the annulus $0\leq t=\log|\zeta|\leq1$, and let $\pi$ denote projection to $X$. The function
$$
Q_u=(1-t)u-Lt(1-t)
$$
is uniformly strictly $\pi^*\omega$-psh for $L$ sufficiently large. Its horizontal block is $(1-t)\omega_u+t\omega$, its mixed block is bounded by a constant times $||u||_{C^1}$, and the second derivative in $t$ of its last term is $2L$. The Schur complement gives a positive lower bound for the full form with respect to a fixed product metric, uniformly on the family.

If $u+h$ is another endpoint in the family with $||h||_{C^2}$ small, put $\theta=C_1||h||_{C^2}<1$. With $C_1$ large enough, the function
$$
(1-\theta)U_u+\theta Q_u+(1-t)h
$$
is a subgeodesic, since the positive lower bound contributed by $\theta Q_u$ absorbs $\ddc((1-t)h)$. Its boundary values are $u+h$ and $0$. The envelope characterization of the weak geodesic bounds it from above by $U_{u+h}$. At $t=0$ their values agree, so comparison of right derivatives yields
$$
v_{u+h}\geq(1-\theta)v_u+\theta(-u-L)-h.
$$
Inequality \eqref{eq:velocity-barriers} bounds $v_u$ uniformly in this family. Interchanging $u$ and $u+h$ gives $||v_{u+h}-v_u||_{L^\infty}\leq C_2||h||_{C^2}$.

The $C^2$ closure of $\Omega$ is compact by Arzel\`a--Ascoli and its elements have $\omega_u\geq k\omega$. Each of them has smooth approximants in $C^2$ with a common $C^2$ bound and $\omega_u\geq(k/2)\omega$. The preceding estimate therefore extends $u\mapsto v_u$ continuously to this compact set. The densities of $\omega^n_u$ also vary uniformly there. The minimizing $a(u)$ lies between $\min_X v_u$ and $\max_X v_u$. Along a convergent sequence, the defining objectives $N(v_u-a)$ converge locally uniformly in $a$. Every cluster point of the minimizers thus minimizes the limiting objective, whose minimizer is unique. It follows that $a(u)$ and $B_u=\lambda G(v_u-a(u))$ depend continuously on $u$, the latter in $C^0(X)$.

Let $P_h=\exp(h\Delta_\omega)$ be the background heat operator. The image of the above compact set under $u\mapsto B_u$ is compact in $C^0(X)$. Since the $P_h$ are contractions in the supremum norm and $P_h B\to B$ uniformly for each continuous $B$, a finite covering gives a single $h>0$ such that $||P_hB_u-B_u||_{L^\infty}\leq\varepsilon/2$ for all these $u$. Set
$$
b_u=P_hB_u-\frac{1}{V}\int_X P_hB_u\,\omega^n_u .
$$
The centering gives mean zero. Since $\frac{1}{V}\int_X B_u\,\omega^n_u=0$, it increases the approximation error by at most $\varepsilon/2$. For fixed $h>0$ the heat operator is continuous from $C^0$ to every $C^m$, which also proves the asserted continuity.
\end{proof}

For a continuous map $T:\overline\Omega\to\cB$ with relatively compact image, the Leray--Schauder degree $\deg(I-T,\Omega,0)$ is defined when $T$ has no boundary fixed point \cite{LeraySchauder34}. Indeed, $||u-T(u)||$ is then bounded away from zero on $\partial\Omega$. Otherwise a convergent subsequence of $T(u_j)$ with $u_j-T(u_j)\to0$ would give a boundary fixed point. One may therefore compute the degree using the Brouwer degree of a sufficiently close approximation with finite-dimensional range.

We use its normalization $\deg(I,\Omega,0)=1$ for $0\in\Omega$, its invariance under jointly continuous homotopies with relatively compact image and no boundary fixed point, and the fact that nonzero degree gives a fixed point in $\Omega$.

\begin{lemma}
\label{lem:degree}
With $b=b_u$ from Lemma \ref{lem:smoothing}, equation \eqref{eq:twisted-path} has a smooth solution in $\Omega$ at $s=1$.
\end{lemma}

\begin{proof}
For $u\in\overline\Omega$ and $0\leq s\leq1$ define $T_s(u)=w$ by solving successively
$$
\Delta_u F=\tr_{\omega_u}\eta_s-c_s+s b_u
\text{ and }\frac{1}{V}\int_X e^F \omega^n=1,
$$
$$
\omega_w^n=e^F\omega^n\text{ and }\frac{1}{V}\int_X w\,\omega^n=0 .
$$
The first equation is compatible. Indeed, $b_u$ has mean zero and $\frac{1}{V}\int_X\tr_{\omega_u}\eta_s\,\omega^n_u=c_s$ by cohomology and $C^2$ approximation. Its coefficients are uniformly elliptic and bounded in $C^{0,\alpha}$, and the right-hand side has a uniform $C^{0,\alpha}$ bound at the fixed heat time. Solving first with mean zero in $\omega^n_u$, the uniform Poincar\'e inequality and the energy identity give an $L^2$ bound. The global Schauder estimate, with interpolation to absorb the lower order norm, then gives a $C^{2,\alpha}$ bound. The additive constant giving mass one is $-\log\left(\frac{1}{V}\int_X e^F \omega^n\right)$ for that first solution and is bounded by its supremum norm.

For the second equation, approximate $F$ in $C^2$ by smooth functions with the same mass normalization and a common $C^{2,\alpha}$ bound. Yau's theorem gives a smooth mean-zero $w$ for each approximate density \cite{Yau78}. The oscillation estimate for bounded densities \cite{Kol98} and Yau's Laplacian estimate give uniform equivalence of $\omega_w$ and $\omega$. The complex Evans--Krylov estimate gives a $C^{2,\nu}$ bound for some $\nu>0$ \cite{TWWY15}. In local charts, differentiating the equation for $\log\det(\omega_w)$ once gives a linear elliptic equation for each first derivative of $w$ with $C^{0,\nu}$ coefficients and right-hand side. Schauder estimates on smaller charts give a global $C^{3,\nu}$ bound, decreasing $\nu$ if necessary. Bounded sets in $C^{3,\nu}$ are relatively compact in $C^{2,\alpha}$ for our fixed $\alpha<1$. Passing to a limit gives the normalized solution for $F$. The maximum principle along the segment between two positive solutions gives uniqueness up to a constant, and the normalization fixes it.

The bounds are uniform on $[0,1]\times\overline\Omega$. For $(s_j,u_j)\to(s,u)$, subsequential limits of $F_j$ in $C^2$ and of $w_j$ in $C^{2,\alpha}$ solve the two normalized equations at $(s,u)$. Uniqueness gives joint continuity. At a fixed point $u=w$, the spatial function $b_u$ is smooth. Alternating Schauder estimates in the Poisson equation and the differentiated Monge--Amp\`ere equation makes $u$ smooth. Every fixed point with $s>0$ thus lies strictly inside $\Omega$ by Lemma \ref{lem:apriori}.

It remains to compute the degree at $s=0$. Since $\eta_0=-C\omega$, the first equation reads $\Delta_u F=C\Delta_u u$. Hence $T_0(u)$ solves the normalized Monge--Amp\`ere equation with density $e^{Cu}/\left(\frac{1}{V}\int_X e^{Cu}\omega^n\right)$. In this map replace $C$ by $c\in[0,C]$. The same estimates for the second equation give a compact continuous homotopy. At a maximum of a nonconstant fixed point $u$, the ratio $\omega_u^n/\omega^n$ is at most one, whereas the normalized exponential at that point is strictly larger than one if $c>0$. Thus a fixed point is constant and equals zero by its normalization. For $c=0$ the map is the constant map $u\mapsto0$. In particular the homotopy has no boundary fixed points, also at $s=0$. Applying invariance along the two homotopies gives
$$
\deg(I-T_1,\Omega,0)=\deg(I-T_0,\Omega,0)=\deg(I,\Omega,0)=1 .
$$
It follows that $T_1$ has a fixed point in $\Omega$, as claimed.
\end{proof}

\begin{proof}[Proof of Proposition \ref{prop:reg-Ekeland}]
By Lemma \ref{lem:degree}, take a smooth solution $u$ at $s=1$. Equation \eqref{eq:twisted-path} says $\bar S-S(u)=b_u$. Lemmas \ref{lem:dual} and \ref{lem:smoothing} give $C_q(u)\leq\sigma+3\varepsilon$, also for $q=\infty$. Choose $a\in\RR$ attaining $d_p(0,u+a)=R(u)$. Then $y=u+a$ has the same metric as $u$, and Lemma \ref{lem:path-bounds} gives $d_p(0,y)\leq D/\varepsilon+\varepsilon$. Finally, note that Proposition \ref{prop:smooth-slope} identifies $C_q(y)$ with $|\partial K|_p(y)$, so we finish the proof.
\end{proof}

\bibliography{ref.bib}
\bibliographystyle{alpha}

\end{document}